\documentclass[fleqn,11pt]{article}
\usepackage{amsmath,amssymb,amsthm,xcolor,framed,esint}
\usepackage[english]{babel}
\usepackage[margin=3cm]{geometry}
\usepackage[only,llbracket,rrbracket]{stmaryrd}	
\usepackage[title]{appendix}

\usepackage[bookmarks]{hyperref}

\newcommand{\R}{{\mathbb R}}
\newcommand{\Z}{{\mathbb Z}}
\newcommand{\B}{{\mathbb B}}
\renewcommand{\S}{{\mathbb S}}

\newcommand{\e}{\varepsilon}
\DeclareMathOperator{\dv}{div}

\DeclareMathOperator{\dist}{dist}
\DeclareMathOperator{\Mob}{M\ddot{o}b_+}
\DeclareMathOperator{\tr}{tr}

\newcommand{\id}{{\mathrm{id}}}

\newtheorem{thm}{Theorem}
\newtheorem{prop}[thm]{Proposition}
\newtheorem{lem}[thm]{Lemma}
\newtheorem{cor}[thm]{Corollary}
\theoremstyle{definition}
\newtheorem{rem}[thm]{Remark}
\newtheorem*{rem*}{Remark}

\numberwithin{equation}{section}

\numberwithin{thm}{section}

\title{On the stability of the M\"obius group of the ball with respect to the $N$-energy}
\date{}

\author{Xavier Lamy
\thanks{
Institut Universitaire de France (IUF) \& Univ Toulouse, CNRS, IMT, Toulouse, France,
xavier.lamy@math.cnrs.fr}
\and Adriano Pisante
 \thanks{
Dipartimento di Matematica Guido Castelnuovo,
 Sapienza Universit\`a di Roma,
Piazzale Aldo Moro 5, 00185 Roma, Italy,
pisante@mat.uniroma1.it
 }
}

\begin{document}

\maketitle

\begin{abstract}
In dimension $N\geq 2$, 
the $N$-Dirichlet integral,
among maps from the unit ball $\B^N$ into $\R^N$ 
which map the boundary $\S^{N-1}$ into itself with degree one,
is  minimized exactly at the
 M\"obius group $\Mob(\B^N)$ of orientation-preserving conformal diffeomorphisms.
 This variational characterization was
 recently observed by
 Martino, Mazowiecka and Rodiac (arXiv 2026).
In this work, we prove a quantitative version of that property:
maps with sufficiently small energy deficit are close to elements in $\Mob(\B^N)$ in terms of the $L^N$ norm of the gradient, with a sharp explicit estimate.
As a corollary,  
we quantitatively characterize  $\Mob(\S^{N-1})$ 
as minimizers of a natural extension energy among degree one maps in $W^{1-\frac1N,N}(\S^{N-1};\S^{N-1})$.
For $N=2$, this extension energy agrees with the squared Gagliardo seminorm on $H^{1/2}(\S^1;\S^1)$
and we recover a recent result by Deng, Sun and Wei (Adv. Math. 2023).
The proof is inspired by other recent stability estimates for  $\Mob(\S^{N-1})$, with respect to different energy functionals.
\end{abstract}

\section{Introduction}

Let $N\geq 2$, $\B^N\subset\R^N$ the open unit ball, and $\Mob(\B^N)$ the M\"obius group of  orientation-preserving conformal diffeomorphisms of $\B^N$, see \textsection\ref{s:mob} for its well-known explicit description.
%
%
In the very recent paper \cite{MartinoMazowieckaRodiac2026} a variational characterization of the M\"obius group has been pointed out:
the M\"obius maps  $\Phi \in \Mob(\B^N)$
minimize the  $N$-energy
\begin{align}
\label{def-E-energy}
E(U)=\fint_{\B^{n}}\bigg(\frac{|\nabla U|^2}{N}\bigg)^{\frac N2}\, dx\,, \qquad U \in W^{1,N}(\B^N;\R^N) \,,
\end{align}
 among maps $U$ from $\B^N$ into $\R^N$ which map $\S^{N-1}$ into itself with degree one
 \cite[Theorem~1.1]{MartinoMazowieckaRodiac2026}.
More precisely, 
 the trace $u=\tr \, U$ of a map $U\in W^{1,N}(\B^N;\R^N)$ belongs to 
the trace space $W^{1-\frac 1N,N}(\S^{N-1};\R^N)$. 
If we assume in addition that
$u$ takes values into 
 $\S^{N-1}$, 
then it has a well-defined topological degree $\deg(u)\in\Z$, which coincides with $\fint_{\B^N}\det(\nabla U)\, dx$, cf \cite{BrezisNirenberg1995}.
Denoting by $\lambda_1,\ldots,\lambda_N\geq 0$ the eigenvalues of $(\nabla U)^T\nabla U$,
 the inequality of arithmetic and geometric means  implies 
\begin{align*}
\frac{1}{N}|\nabla U|^2
=\frac{\lambda_1+\ldots +\lambda_N}{N}
\geq (\lambda_1\cdots\lambda_N)^{\frac 1N}=|\det \nabla U|^{\frac 2N}\,,
\end{align*}
with equality if and only if $(\nabla U)^T\nabla U$ is a homothety at any point, that is, $U$ is conformal.
If $\deg(u)=1$ we deduce that
\begin{align*}
E(U)\geq   \fint_{\B^n} \det\nabla U\, dx = 1\,,
\end{align*}
with equality if and only if $U$ is conformal and orientation-preserving.
This inequality can be rewritten 
as the nonnegativity of the energy deficit
\begin{align}
\label{eq:en-deficit}
\delta(U)=E(U)-1=\fint_{\B^n}\bigg(\frac{|\nabla U|^2}{N}\bigg)^{\frac N2} dx -1\,,
\end{align}
which vanishes exactly on $\Mob(\B^n)$ among maps $U$ with sphere-valued trace of degree one.
Our  main result provides a sharp stability estimate associated with this minimality property that amounts to an explicit positive lower bound for the energy deficit \eqref{eq:en-deficit}.

\begin{thm}\label{t:stab_est}
For each $N\geq 2$ there exists $C=C(N)>0$ such that
\begin{align}\label{eq:stab_est}
\inf_{\Phi\in\Mob(\B^N)}\int_{\B^N}|\nabla (U-\Phi)|^{N}\, dx 
\leq 
C \, \big(E(U)-1\big)\,,
\end{align}
for all $U\in W^{1,N}(\B^N;\R^{N})$ such that $u=\tr U$ is $\S^{N-1}$-valued
with $\deg(u)=1$.
\end{thm}

This estimate is conformally invariant: replacing $U$ by $U\circ\Phi$ for any $\Phi\in\Mob(\B^N)$ leaves both sides  of \eqref{eq:stab_est} unchanged while preserving the class of competitors. Thus, according to Theorem \ref{t:stab_est} maps of almost minimal energy, i.e., having small energy deficit, are close to elements of the M\"obius group. Moreover, in view of conformal invariance they are actually close to the identity map up to precomposition by a suitable element of $\Mob(\B^N)$.


Theorem~\ref{t:stab_est} has a natural consequence on the stability of M\"obius maps of the sphere in the trace space
\[ W^{1-\frac 1N,N}(\S^{N-1};\R^N)=\{ u \in L^N (\S^{N-1};\R^N) \, \, \, \hbox{s.t.} \, \, \,|u|_{W^{1-\frac 1N,N}} <\infty \}\, , \]
defined in terms of the Gagliardo seminorm
\begin{equation}
\label{eq:gagliardo}
|u|^N_{W^{1-\frac 1N,N}}=\int_{\S^{N-1}} \int_{\S^{N-1}} \frac{|u(x)-u(y)|^N}{|x-y|^{2N-2}} \, d \mathcal{H}^{N-1}(x) \, d\mathcal{H}^{N-1}(y) \, .
\end{equation}
Starting from \eqref{def-E-energy} it is natural to induce an energy functional on the trace space as follows,
\begin{align}
\label{def-e-energy}
\mathcal{E}(u)=\inf \{ E(U)\colon U \in W^{1,N}(\B^N;\R^N) \, \, \, \hbox{s.t.} \, \, \tr U=u \} \, ,
\end{align}
so that $\mathcal{E}(u)=E(\widetilde{U})$, where the optimal map $\widetilde{U}\in W^{1,N}(\B^N;\R^N)$ is the N-harmonic extension of $u$ to $\B^N$. 
Boundedness of the trace operator $W^{1,N}(\B^N)\to W^{1-1/N,N}(\S^{N-1})$,
and existence of a bounded right inverse $W^{1-1/N,N}(\S^{N-1})\to W^{1,N}(\B^N)$, 
classically imply that the seminorm  $| u|_\mathcal{E}=( \mathcal{E}(u))^{1/N}$
is equivalent to \eqref{eq:gagliardo} for all $N \geq 2$.
For $N=2$ these two seminorms even coincide at 
 any given map $u$ up to a constant factor, as follows by computing both the Dirichlet integral of the harmonic extension and the Gagliardo seminorm of $u$ by Fourier expansion.

Now recall that the M\"obius group $\Mob(\S^{N-1})$
of orientation-preserving conformal diffeomorphisms of $\S^{N-1}$ 
coincides with the family of boundary restrictions $\phi=\tr \Phi$ of elements $\Phi \in \Mob(\B^N)$. 
This induces in fact an isomorphism $\Mob(\S^{N-1}) \simeq \Mob(\B^N)$ because each conformal map from the sphere to itself has a unique conformal extension to the ball, see \textsection\ref{s:mob}. 
As a consequence,
the energy functional $\mathcal{E}(\cdot)$ defined in \eqref{def-e-energy} 
inherits the conformal invariance of $E$, i.e., $\mathcal{E}(u\circ \phi)=\mathcal{E}(u)$ for any $u \in W^{1-\frac 1N,N}(\S^{N-1};\R^N)$ and  $\phi \in \Mob(\S^{N-1})$. 
By change of variable, the Gagliardo seminorm \eqref{eq:gagliardo} is also conformally invariant.
Therefore Theorem~\ref{t:stab_est} readily
 yields the following conformally invariant version at the boundary.

\begin{cor}\label{c:bd_stab_est}
For each $N\geq 2$ there exists $C=C(N)>0$ such that
\begin{align}\label{eq:bd_stab_est}
\inf_{\phi\in \Mob(\S^{N-1})}
|u-\phi|^N_{W^{1-\frac 1N,N}}
\leq 
C \, \big(\mathcal{E}(u)-1\big)\,,
\end{align}
for all $u\in W^{1-\frac1N,N}(\S^{N-1};\S^{N-1})$ such that $\deg(u)=1$.
\end{cor}

Inequality \eqref{eq:bd_stab_est} follows from \eqref{eq:stab_est}
applied to the $N$-harmonic extension  $U$ of $u$, 
once we apply the definition of $|\cdot|_\mathcal{E}$ and its equivalence with \eqref{eq:gagliardo}.
In particular, this characterizes  $\Mob(\S^{N-1})$ as the set of minimizers of \eqref{def-e-energy} among maps in $W^{1-\frac1N,N}(\S^{N-1};\S^{N-1})$ of degree one, a result already proved in \cite{MironescuPisante2004} for $N=2$.
In that two-dimensional setting, 
the stability estimate \eqref{eq:bd_stab_est}
has already been established in \cite[Theorem 1.3]{DengSunWei2023} 
with a direct argument in the space $H^{1/2}(\S^1;\S^1)$, 
and Theorem \ref{t:stab_est} provides an alternative route to that result.

Recently, similar stability properties of  $\Mob(\S^{N-1})$ among sphere-valued maps of degree one have been investigated,
for the $(N-1)$-energy
 instead of the extension energy \eqref{def-e-energy}.
In that context, the natural space is $W^{1,N-1}(\S^{N-1};\S^{N-1})$ and an analogue of \eqref{eq:bd_stab_est} is proved  in \cite{GuerraLamyZemas2025},
as a generalization of the case $N=3$ established in
\cite{BMMS2021}, with alternative proofs in \cite{Topping2020,HirschZemas2022}.
In that case $N=3$, there are also conformal transformations of $\S^2$ with higher degrees, 
and their stability analysis 
in the space $H^1(\S^2;\S^2)$ is much more involved \cite{Rupflin2023}. Similarly, for $N=2$ higher degree conformal transformations of $\S^1$ are given as boundary values of finite Blaschke products and their quantitative stability in  $H^{1/2}(\S^1;\S^1)$ is discussed in \cite{DengSunWei2023}.  
Finally, other types of stability estimates for  $\Mob(\S^{N-1})$ can also be found in \cite{LuckhausZemas2022,GuerraLamyZemas}.

The proof of the stability estimate \eqref{eq:stab_est} follows in fact a strategy similar to \cite{HirschZemas2022,GuerraLamyZemas2025}.
The role played there by 
 the Poincar\'e inequality in $H^1(\S^{N-1})$ 
 is replaced here by the $L^2$ trace inequality in $H^1(\B^N)$.
 Another important ingredient is to estimate  the distance to linear isometries from the distance to  linear maps : here we require a new argument, which is actually simpler than in  \cite{HirschZemas2022,GuerraLamyZemas2025} and would also apply there.

Note that Theorem~\ref{t:stab_est} cannot be proved relying only on a linearization argument,
since a coercivity estimate for the second variation of the energy deficit $\delta$
is, by nature, quadratic, 
but the natural $W^{1,N}$ distance in the left-hand side of \eqref{eq:stab_est}
cannot come from a quadratic structure.
The same difficulty is present in the stability of $W^{1,p}$ Sobolev inequalities,
and was resolved in \cite{FigalliZhang2022} 
by exploiting in a smart way the strict convexity of $|\cdot|^p$ for $p>1$.
As in \cite{GuerraLamyZemas2025,GuerraLamyZemas}, 
an important tool here is the improved convexity inequality established in 
\cite[Lemma~2.1]{FigalliZhang2022}.

\begin{rem}\label{r:sharp}
The boundary stability estimate \eqref{eq:bd_stab_est}
 is sharp in the sense that
one can find a sequence $u_k\in W^{1-1/N,N}(\S^{N-1};\S^{N-1})$ with $\deg(u_k)=1$, 
$\mathcal E(u_k)\to 1$ and 
\[
 \inf_{\phi\in\Mob(\S^{N-1})}|u_k-\phi|^N_{W^{1-1/N,N}} 
\gtrsim \mathcal E(u_k)-1 > 0 \,.\] 
We provide an example in \textsection\ref{s:sharp}.
This also implies that the stability estimate \eqref{eq:stab_est} is sharp: 
the harmonic extension $U_k$ of $u_k$ makes both  sides of \eqref{eq:stab_est} converge  to zero at the same rate.
\end{rem}

The article is organized as follows.
After gathering in \textsection\ref{s:mob} a few well-known facts about M\"obius maps, 
the proof of Theorem~\ref{t:stab_est} is divided into four steps presented in \textsection\ref{s:zero_avg}-\ref{s:proof_stab_est_0},
and we show that the estimate is sharp in \textsection\ref{s:sharp}.

\section{Preliminaries on the M\"obius group of the ball}
\label{s:mob}

M\"obius transformations of $\overline{\R^N}=\R^N \cup \{ \infty\}$ 
are finite compositions of rotations, translations, dilations and reflections with respect to planes and spheres (see, e.g., \cite[Chapter 3]{beardon83} for an introduction). 
A theorem by Liouville (see, e.g., \cite[Chapter 2]{Iwaniec2002}) shows that these are the only 
conformal (i.e., angle-preserving) diffeomorphisms of $\overline{\R^N}$ for $N\geq 3$.
Liouville's theorem actually comes with a unique continuation property.
For any non-empty connected open
$\Omega\subset\R^n$, 
if a smooth $U\colon\Omega\to\R^n$ is  orientation-preserving and conformal, 
that is, 
\begin{align*}
\det(\nabla U)\geq 0\quad\text{and }(\nabla U)^T\nabla U =\frac{|\nabla U|^2}{N} I\quad\text{ in }\Omega\,,
\end{align*}
then it
is either constant or the restriction to $\Omega$ of a M\"obius transformation $\Phi\in\Mob(\overline{\R^N})$ with $\Phi^{-1}(\infty)\notin\Omega$.
In fact, this is true for any  $U\in W^{1,N}(\Omega;\R^N)$ which is orientation-preserving and conformal a.e., see \cite[Chapter 5]{Iwaniec2002}.

If we impose in addition  $\Phi(\B^N)=\B^N$, 
then by definition $\Phi \in \Mob(\B^N)$, moreover $\Phi$ induces by restriction an orientation-preserving conformal diffeomorphism of 
$\partial \B^N=\mathbb S^{N-1}$, 
that is, an element of the M\"obius group $\Mob(\S^{N-1})$.
Conversely, given any $\phi\in\Mob(\S^{N-1})$, there exists a unique $\Phi\in\Mob(\B^N)$ such that $\Phi\lfloor \S^{N-1} =\phi$, see e.g. \cite[Theorem~4.4.5]{ratcliffe06}.
Explicitly, one may represent any $\Phi\in\Mob(\B^N)$ as
\begin{align}\label{eq:rep_Mob_Bn}
\Phi
&
=Q\tau_b,\quad Q\in SO(N)\,,
\quad b\in\B^N\,,
\\
\text{where }
\tau_b(x)
&
=
\frac{(1-|b|^2)x+(|x|^2+2x\cdot b + 1)b }
{|b|^2|x|^2+2x\cdot b +1}\,.
\nonumber
\end{align}
Indeed one checks that $\tau_b\in\Mob(\B^N)$ maps $0$ to $b$, see e.g. \cite[\textsection{4.5}]{ratcliffe06}.
So, letting $a=\Phi(0)$ we see that $\Psi=\tau_{a}^{-1}\circ\Phi\in\Mob(\B^N)$
maps $0$ to $0$.
This implies $\Psi(x)=Qx$ for some $Q\in SO(N)$, see e.g. \cite[Theorem~4.4.8]{ratcliffe06},
and we conclude that $\Phi(x)=\tau_{a}(Qx)=Q\tau_b(x)$ with $b=Q^T  a$.

%
%

\section{Reduction to traces with zero average}
\label{s:zero_avg}

As in \cite{LuckhausZemas2022,Topping2020,HirschZemas2022,GuerraLamyZemas2025,GuerraLamyZemas}, 
a crucial ingredient in our proof of Theorem~\ref{t:stab_est}
is that one can 
 use the conformal invariance of 
the stability estimate \eqref{eq:stab_est} 
to
reduce its proof to the case of traces with zero average.
Recall that $W^{1-\frac 1N,N}(\S^{N-1};\S^{N-1})\subset\mathrm{VMO}(\S^{N-1};\S^{N-1})$ and that any map $u$ in that latter space has a well-defined topological degree \cite{BrezisNirenberg1995}.

\begin{lem}\label{l:zero_avg}
For any $u\in \mathrm{VMO}(\S^{N-1};\S^{N-1})$ with $\deg(u)\neq 0$, there exists $\phi\in \Mob(\S^{N-1})$ such that $u\circ\phi$ has zero average.
\end{lem}

\begin{proof}
This is proved in \cite[Lemma~2.5]{GuerraLamyZemas2025} 
for $u\in W^{1,N-1}(\S^{N-1};\S^{N-1})$.
Here we use a slightly different approximation argument to deal with the larger class of $\mathrm{VMO}$ maps.
The new key ingredient is the estimate \eqref{eq:modVubdry} below, 
which emphasizes the natural role of the $\mathrm{VMO}$ class for this result.

To simplify notation we denote by $\theta$ the normalized $\mathcal H^{N-1}$ measure on $\S^{N-1}$.
For any $b\in\B^N$ we let $\phi_b:=\tau_b\lfloor\S^{N-1}\in\Mob(\S^{N-1})$ be the 
M\"obius map of the sphere induced by \eqref{eq:rep_Mob_Bn}.
We also  denote by   $\mu_b\in\mathcal M(\S^{N-1})$
the probability measure
$\mu_b :=
(\phi_b)_\sharp \theta$,
so that
\begin{align}\label{eq:Vu}
V_u(b):=\int_{\S^{N-1}}u\,d\mu_b =\fint_{\S^{N-1}}u\circ\phi_b\, d\theta\,,
\qquad\forall u\in L^1(\S^{N-1})\,.
\end{align}
Note that this is well-defined for any integrable $u$ because $\phi_b$ is a diffeomorphism, hence $\mu_b$ is absolutely continuous with respect to $\theta$.
The inverse of $\phi_b$ is $\phi_{-b}$, and direct calculation shows that its differential
$D\phi_{-b}(x)\colon T_x\S^{N-1}\to T_{\phi_{-b}(x)}\S^{N-1}$ 
satisfies
\begin{align*}
D\phi_{-b}(x)v \cdot D\phi_{-b}w =\bigg(\frac{1-|b|^2}{|x-b|^2}\bigg)^2v\cdot w \qquad\forall v,w\in T_x\S^{N-1}\,.
\end{align*}
By change of variable we deduce that the density $\psi_b:=d\mu_b/d\theta$ has the explicit  expression
\begin{align}
\psi_b(x)=\det(D\phi_b^{-1}(x))=\det(D\phi_{-b}(x))=
\bigg( \frac{1-|b|^2}{|x-b|^2}\bigg)^{N-1}\quad\forall (x,b)\in \S^{N-1}\times \B^N\,.
\label{eq:psib}
\end{align}
This implies in particular, by dominated convergence, that the M\"obius extension $V_u$ defined 
by \eqref{eq:Vu} is continuous on $\B^N$ for any integrable $u$.

That formula also implies $\psi_b(x)\to 0$ locally uniformly on $\S^{N-1}\setminus \lbrace b_0\rbrace$ if  $b\to b_0\in\S^{N-1}$.
If $u$ is continuous, we deduce the convergence $V_u(b)\to u(b_0)$ as $b\to b_0\in\S^{N-1}$, 
so $V_u$ is continuous on $\overline \B^{N-1}$ after extending it by $u$ on $\S^{N-1}$.
If we know in addition that $u\in C(\S^{N-1};\S^{N-1})$ has nonzero degree, we infer that $V_u$ must vanish at some $b\in \B^N$, thus proving Lemma~\ref{l:zero_avg} for continuous maps $u$.
Our goal is to obtain the same conclusion for $u\in \mathrm{VMO}(\S^{N-1};\S^{N-1})$,
by using the existence of 
\begin{align*}
(u_k)\subset C(\S^{N-1};\S^{N-1})
\text{ such that }\deg(u_k)\neq 0
\text{ and }
u_k\to u\text{ in }\mathrm{BMO}(\S^{N-1})\,,
\end{align*}
 see e.g. \cite{BrezisNirenberg1995}.
By what precedes, there exists $b_k\in \B^N$ such that $V_{u_k}(b_k)=0$.
After extracting a subsequence we may assume $b_k\to b_*\in \overline \B^N$.
We claim that $b_*\in\B^N$.
Then, since  $V_{u_k}\to V_u$ locally uniformly on $\B^N$
thanks to the convergence $u_k\to u$ in $L^1(\S^{N-1})$ and the continuity of $(x,b)\mapsto \psi_b(x)$  on $\S^{N-1}\times \B^N$, we deduce that $V_u(b_*)=0$
and thus conclude  the proof of Lemma~\ref{l:zero_avg}.

It remains to prove our claim that $b_*\in\B^N$.
For $u\in L^1(\S^{N-1})$ we define its maximal mean oscillation at scale $\rho\in (0,2]$ by
\begin{align*}
M_\rho(u):=\sup_{z\in\S^{N-1}}\sup_{0<r<\rho}\fint_{C_r(z)}\fint_{C_r(z)}|u(x)-u(y)|\, 
d\theta(x)\, d\theta(y)
\,,
\end{align*}
where $C_r(z)$ is the spherical cap 
\begin{align*}
C_r(z):=B_r(z)\cap \S^{N-1}
=\Big\lbrace x\in \S^{N-1}\colon x\cdot z > 1-r^2/2\Big\rbrace\,.
\end{align*}
It satisfies $M_\rho(u)\leq \|u\|_{\mathrm{BMO}}$, and if $u\in\mathrm{VMO}(\S^{N-1})$ then $M_\rho(u)\to 0$ as $\rho\to 0$, see e.g. \cite{BrezisNirenberg1995}.
With this notation, we claim that 
the M\"obius extension \eqref{eq:Vu} of any measurable $u\colon \S^{N-1}\to\S^{N-1}$ satisfies
\begin{align}\label{eq:modVubdry}
\big||V_u(b)|-1\big|
&
\leq M_{2\rho}(u) + \frac{C}{\rho^{2N-2}} (1-|b|^2)^{N-1}
\,.
\end{align}
If $u$ is $\mathrm{VMO}$, the first term in the right-hand side is arbitrarily small at small scales $\rho$, 
which then ensures that $V_u(b)$ is arbitrarily close to the sphere as $|b|\to 1$.
This property is very natural in the context of $\mathrm{VMO}$ maps and 
very similar to the key property that allows to define their degree: small scale averages stay close to the image of the map, see \cite[\textsection{I.1}]{BrezisNirenberg1995}.
Here, small scale averaging is replaced by the average in \eqref{eq:Vu} which, 
thanks to \eqref{eq:psib}, puts most of the weight on small scales if $b$ is close enough to a boundary point, see also Remark~\ref{r:kernel}.

Applying \eqref{eq:modVubdry} to our sequence $(u_k)\subset C(\S^{N-1};\S^{N-1})$ 
and using the triangle inequality to estimate $M_{2\rho}(u_k)\leq \|u_k-u\|_{\mathrm{BMO}}+M_{2\rho}(u)$ gives
\begin{align*}
\big||V_{u_k}(b)|-1\big|
&
\leq \|u-u_k\|_{\mathrm{BMO}} + M_{2\rho}(u) + \frac{C}{\rho^{2N-2}} (1-|b|^2)^{N-1}\,.
\end{align*}
Fixing $k_0$ such that $\|u-u_k\|_{\mathrm{BMO}}\leq 1/6$ for all $k\geq k_0$ and $\rho>0$ such that $M_{2\rho}(u)\leq 1/6$,  
we deduce the existence of  $\delta>0$ such that 
\begin{align*}
\big||V_{u_k}(b)|-1\big| \leq \frac 12 \qquad\text{if } k\geq k_0
\text{ and } |b|\geq 1-\delta\,.
\end{align*}
As a consequence, the zeros $b_k$ of $V_{u_k}$ must lie in $B_{1-\delta}$, and their limit $b_*$ satisfies $b_*\in \B^N$, as claimed.

In order to complete the proof of Lemma~\ref{l:zero_avg} 
we now turn to the proof of \eqref{eq:modVubdry}.
For any $b\neq 0$, setting $\xi_b:=b/|b|$,
we observe that the density $\psi_b(x)$ given by \eqref{eq:psib} is a smooth increasing function of $t=x\cdot\xi_b\in [-1,1]$, so we can rewrite it as
\begin{align*}
\psi_b(x)=
\psi_b(-\xi_b)
+\int_{-1}^{x\cdot\xi_b} \alpha_b(t)\, dt\,,
\quad
\alpha_b 
\geq 0\,.
\end{align*}
Using Fubini's theorem this implies, for any $f\in L^1(\S^{N-1})$, 
\begin{align}
\int_{\S^{N-1}}f \,d\mu_b 
&
=\psi_b(-\xi_b)\int_{\S^{N-1}}f\, d\theta 
+\int_{-1}^1 \int_{\lbrace x\cdot\xi_b >t\rbrace}f(x)\,d\theta(x) \, \alpha_b(t)\, dt
\nonumber
\\
&
=\psi_b(-\xi_b)\int_{\S^{N-1}}f\, d\theta 
+\int_{0}^2 \int_{\lbrace x\cdot\xi_b >1-r^2/2\rbrace}f(x)\,d\theta(x) \, \alpha_b(1-r^2/2)\, 2r\,dr
\nonumber
\\
&
=\int_{[0,2]}\fint_{C_{r}(\xi_b)} f\, d \theta \, d\nu_b(r)\,,
\label{eq:mubnub}
\end{align}
where $\nu_b$ is a probability measure on $[0,2]$, as follows by taking $f\equiv 1$.
Further, for any measurable $u\colon \S^{N-1}\to\S^{N-1}$, 
integrating the inequality 
$||V_u(b)|-1|\leq |V_u(b)-u(x)|$ against $d\mu_b(x)$ gives
\begin{align*}
\big||V_u(b)|-1\big|
&
\leq \int_{\S^{N-1}}\int_{\S^{N-1}}|u(x)-u(y)|\,d\mu_b(x)\, d\mu_b(y)
\\
&
=\int_{[0,2]}\int_{[0,2]} \fint_{C_r(\xi_b)}\fint_{C_{s}(\xi_b)} |u(x)-u(y)|\,d\theta(x)\,d\theta(y)\, d\nu_b(r)\,d\nu_b(s)\,.
\end{align*}
For any $\rho\in (0,1]$, separating $[0,2]\times [0,2]$ into $[0,2\rho)\times [0,2\rho)$ and its complement,  we deduce
\begin{align*}
\big||V_u(b)|-1\big|
&
\leq M_{2\rho}(u) + 2\int_{[2\rho,2]} \int_{[0,2]}\fint_{C_r(\xi_b)}\fint_{C_{s}(\xi_b)} |u(x)-u(y)|\,d\theta(x)\,d\theta(y)\, d\nu_b(r)\,d\nu_b(s)
\\
&
\leq M_{2\rho}(u)+4  \,\nu_b([2\rho,2])\,.
\end{align*}
Taking $f=\mathbf 1_{\S^{N-1}\setminus C_{\rho}(\xi_b)}$ in \eqref{eq:mubnub}
gives $\nu_b([2\rho,2])\leq C \mu_b(\S^{N-1}\setminus C_{\rho}(\xi_b))$ 
for an absolute constant $C>0$.
Combining this with the expression \eqref{eq:psib} of the density $\psi_b=d\mu_b/d\theta$,
we obtain  \eqref{eq:modVubdry}.
\end{proof}

\begin{rem}\label{r:kernel}
It is interesting to observe that the kernel $K(x,b)=\psi_b(x)$ given in \eqref{eq:psib} is the Poisson kernel for the Laplace operator in the hyperbolic space $\mathbb{H}^N$, when described using the Poincar\'e ball model (see, e.g., \cite[Chapter 5]{stoll2016}). As a consequence, the function $V_u$ in \eqref{eq:Vu} given by  $V_u(b)=\int_{\S^{N-1}}K(x,b) \, d\theta (x)$ is nothing but the harmonic extension of $u$ to $\mathbb{H}^N$. 
Moreover, inequality \eqref{eq:modVubdry} for  $u\in \mathrm{VMO}(\S^{N-1};\S^{N-1})$ just shows that $|V_u(b)| \to 1$ as $b$ goes to the boundary (at infinity) $\S^{N-1}=\partial_\infty \mathbb{H}^N$.
Note that when $K(x,b)=\frac{1-|b|^2}{|b-x|^N}$ is the Euclidean Poisson kernel of the unit ball $\B^N$, then $V_u$ is the (Euclidean) harmonic extension of $u\in VMO$ to the ball and still $|V_u(b)| \to 1$ as $b$ goes to its boundary as a particular instance of \cite[Theorem A3.2]{BrezisNirenberg1996}.
\end{rem}

 Equipped with Lemma~\ref{l:zero_avg}, 
Theorem~\ref{t:stab_est} becomes a relatively direct consequence of the following 
estimate, where the degree assumption is replaced by an assumption of zero average.

\begin{prop}\label{p:stab_est_O}
There exists $C=C(N)>0$ such that
\begin{align}\label{eq:stab_est_O}
\min_{Q\in O(N)}\int_{\B^N}|\nabla U-Q|^{N}\, dx 
\leq 
C \, \delta(U)\,,
\end{align}
for all $U\in W^{1,N}(\B^N;\R^{N})$ such that $u=\tr U$ is $\S^{N-1}$-valued and has zero average.
\end{prop}

\begin{proof}[Proof of Theorem~\ref{t:stab_est} from Proposition~\ref{p:stab_est_O}]
Let $U\in W^{1,N}(\B^N;\R^N)$ such that $U=\tr u$ maps
 $\mathbb S^{N-1}$ into $\mathbb S^{N-1}$ with degree one.
By Lemma~\ref{l:zero_avg} there exists $\phi\in\Mob(\S^{N-1})$
such that $\tilde u=u\circ\phi$ has zero average.
Let $\Phi\in\Mob(\B^N)$ the unique conformal extension of $\phi$, 
then $\widetilde U=U\circ\Phi$ satisfies the assumptions of Proposition~\ref{p:stab_est_O},
so there exists $Q\in O(N)$ such that
\begin{align*}
\fint_{\B^N}|\nabla (U-Q\Phi^{-1})|^N\, dx 
= 
\fint_{\B^N}|\nabla \widetilde U -Q|^N\, dx \leq \delta(\widetilde U)=\delta(U)\,.
\end{align*}
This proves \eqref{eq:stab_est} provided $Q\in SO(N)$, i.e. $\det(Q)\neq -1$.
Since $1=\deg(u)=\deg(\tilde u)=\fint\det(\nabla\widetilde U)\,dx$, we have
\begin{align*}
|1-\det(Q)|
&
\leq \fint_{\B^N}|\det(\nabla\widetilde U)-\det(Q)|\, dx 
\leq \fint_{B^N}|\nabla \widetilde U-Q| (1 + |\nabla \widetilde U|^{N-1})\, dx 
\\
&
\leq C\|\nabla \widetilde U-Q\|_{L^N(\B^N)}
\Big(1+\|\nabla\widetilde U\|_{L^N}^{N-1}\Big)
\leq C\delta(U)^{\frac 1N}(1+\delta(U))^{N-1}\,,
\end{align*}
so there exists $\delta_0=\delta_0(N)>0$ such that, if $\delta(U)\leq \delta_0$, then $Q\in SO(N)$ and \eqref{eq:stab_est} is established.
In the remaining alternative $\delta(U)\geq \delta_0$, we have
\begin{align*}
\fint_{\B^N}|\nabla U-I|^N\, dx \leq C (1+\delta(U))\leq C(\delta_0^{-1}+1)\delta(U)\,,
\end{align*}
hence \eqref{eq:stab_est} is automatically satisfied.
\end{proof}

The next subsections are devoted to the proof of Proposition~\ref{p:stab_est_O}.
The main observation, inspired by \cite{LuckhausZemas2022}, is that, for a trace $u$ with zero average, 
the inequality $\delta(U)\geq 0$ also follows from Jensen's inequality
\begin{align*}
\fint_{B^N} |\nabla U|^N\, dx \geq \bigg(\fint_{\B^N}|\nabla U|^2\, dx \bigg)^{\frac N2}\,,
\end{align*}
together with the trace inequality $\|\nabla U\|_{L^2}\geq c \|u\|_{L^2}$ with optimal constant.
This suggests to prove the stability estimate \eqref{eq:stab_est_O} 
by combining a stability estimate for the trace inequality
and an improved convexity inequality.

\section{Stability of the trace inequality}

In this section we establish a stability estimate for the sharp $L^2$ trace inequality.

\begin{lem}\label{l:trace}
Let  $U\in W^{1,2}(\B^N;\R^N)$ such that $u=\tr U \in L^2(\S^{N-1};\R^N)$ has zero average.
Then there exists $A_u\in\R^{N\times N}$ such that $L_u\colon x\mapsto A_ux$ is orthogonal to $u-L_u$ in $L^2(\mathbb S^{N-1};\R^N)$, and
\begin{align}\label{eq:improved_trace}
\frac 1N \fint_{\B^N}|\nabla U|^2\, dx 
&
\geq
\fint_{\S^{N-1}}|u|^2\, d\mathcal H^{N-1} + \fint_{\S^{N-1}}|u-L_u|^2\,d\mathcal H^{N-1}
\\
&
=
2\fint_{\S^{N-1}}|u|^2\, d\mathcal H^{N-1} - \fint_{\S^{N-1}}|L_u|^2\,d\mathcal H^{N-1}\,.
 \nonumber
\end{align}
\end{lem}

\begin{proof}
Denote by $U^h$ the harmonic extension of $u$, namely the unique solution in $H^1(\B^N;\R^N)$ of the problem 
\begin{align*}
\Delta U^h=0\text{ in }\B^N,\quad U_h =u \text{ on }\S^{N-1}\,.
\end{align*}
Then, testing the previous equation with $U-U^h \in H^1_0(\B^N;\R^N)$ we have
\begin{align*}
\int_{\B^N}|\nabla U|^2\, dx 
=\int_{\B^N}|\nabla (U-U^h)|^2\, dx  +\int_{\B^N}|\nabla U^h|^2\, dx
\geq \int_{\B^N}|\nabla U^h|^2\, dx \,.
\end{align*}
Fix a Hilbert basis 
\begin{align*}
\lbrace\psi_{k,\ell}\colon k\geq 0,\, \ell\in I_k\rbrace\subset L^2(\S^{N-1};\R^N)\,,
\end{align*}
 consisting of vector-valued spherical harmonics,
\begin{align*}
-\Delta_{\mathbb S^{N-1}}\psi_{k,\ell}=\lambda_k\psi_{k,\ell},\quad \lambda_k=k^2+k(N-2)\,,
\quad \fint_{\S^{N-1}}|\psi_{k,\ell}|^2\,d\mathcal H^{N-1}=1\,.
\end{align*}
For any $k\geq 0$, the maps $\lbrace\psi_{k,\ell}\rbrace_{\ell\in I_k}$ span the restrictions of $k$-homogeneous harmonic polynomials (with values in $\R^N$).
In particular, $\lbrace\psi_{0,\ell}\rbrace$ span the constants and $\lbrace\psi_{1,\ell}\rbrace$ span the restrictions of linear maps.
Decompose $u\in L^2(\S^{N-1};\R^N)$ as
\begin{align*}
u=\sum_{k\geq 1}\sum_{\ell\in I_k} a_{k,\ell}\psi_{k,\ell}\,,\qquad a_{k,\ell}=\fint_{\S^{N-1}}u\cdot\psi_{k,\ell}\,d\mathcal H^{N-1}\,.
\end{align*}
There are no constant modes $k=0$ because $u$ has zero average.
Then its harmonic extension $U_h$ is given, in polar coordinates $x=r\omega$, $r\in (0,1)$, $\omega\in\S^{n-1}$, by
\begin{align*}
U^h(r\omega)
&=
\sum_{k\geq 1}\sum_{\ell\in I_k} a_{k,\ell}r^k \psi_{k,\ell}(\omega)\,,
\end{align*}
and, using the fact that $\mathcal H^{N-1}(\S^{N-1})=N|\B^N|$ and the identities satisfied by the spherical harmonics, we deduce
\begin{align*}
\frac 1N \fint_{\B^N}|\nabla U^h|^2\, dx 
&
=\sum_{k\geq 1} \sum_{\ell\in I_k} k a_{k,\ell}^2
=\fint_{\S^{N-1}}|u|^2\, d\mathcal H^{N-1} +\sum_{k\geq 2} \sum_{\ell\in I_k} (k-1) a_{k,\ell}^2\,, 
\end{align*}
Denote by $L_u$ the linear part of $u$, given by
\begin{align*}
L_u=\sum_{\ell\in I_1}a_{1,\ell}\psi_{1,\ell}\,,
\quad L_u\colon\omega\mapsto A_u\omega\,,
\quad A_u=\nabla U^h(0)\in\R^{N\times N}\,,
\end{align*}
which is orthogonal to $u-L_u$ since they are combinations of different spherical harmonics.
Then by the above identities
we have
\begin{align*}
&
\fint_{\S^{N-1}}|u-L_u|^2\,d\mathcal H^{N-1} 
=\sum_{k\geq 2}\sum_{\ell\in I_k} a_{k,\ell}^2 
\\
&
\leq \sum_{k\geq 2} \sum_{\ell\in I_k} (k-1) a_{k,\ell}^2
= 
\frac 1N \fint_{\B^N}|\nabla U^h|^2\, dx 
-
\fint_{\S^{N-1}}|u|^2\, d\mathcal H^{N-1}\,.
\end{align*}
This gives \eqref{eq:improved_trace},
where the last equality follows from
the orthogonality of $L_u$ and $u-L_u$.
\end{proof}

\section{A preliminary estimate}
\label{s:prelim_est}

In this section we use 
an inequality from \cite{FigalliZhang2022} which quantifies the strict convexity of $|\cdot |^N$,
in order to establish \eqref{eq:stab_est_O} up to an error term, in a fashion very similar to \cite{GuerraLamyZemas2025}.

\begin{lem}\label{l:prelim_est}
Let $U\in W^{1,N}(\B^N;\R^N)$ such that its trace $u=\tr U$ is sphere-valued and has zero average. 
For any $Q\in O(N)$ we have
\begin{align}\label{eq:prelim_est}
\fint_{\B^N}|\nabla U- Q|^N\, dx \leq C \delta(U)+ C|A_u-Q|^2\,,
\end{align}
for some $C=C(N)>0$ and with $A_u\in\R^{N\times N}$ as in Lemma~\ref{l:trace}.
\end{lem}

\begin{proof}
Let $Q\in O(N)$ and consider the map $V_Q(x)=U(x)-Qx$, 
whose trace $v_Q=\tr V_Q$ satisfies $v_Q(x)=u(x)-Qx$ for $x\in\S^{N-1}$.
In particlar, $v_Q$ also has zero average.
For any $\kappa\in (0,1)$ we have the pointwise inequality
\begin{align*}
|\nabla U|^N 
&
=|Q+\nabla V_Q|^N
\\
&
\geq
|Q|^N +N|Q|^{N-2} \langle Q,\nabla V_Q\rangle
+(1-\kappa) \frac N2 |Q|^{N-2}|\nabla V_Q|^2 +c N^{\frac N2}|\nabla V_Q|^N\,,
\end{align*}
for some $c=c(\kappa,N)>0$, 
which follows from \cite[Lemma~2.1(ii)]{FigalliZhang2022}.
Since $|Q|^2=N$, 
after integration
this gives
\begin{align*}
&
\delta(U)
-c\fint_{\B^N}|\nabla V_Q|^N\, dx
\geq \fint_{\B^{N}}\langle Q,\nabla V_Q\rangle \, dx +\frac{1-\kappa}{2}\fint_{\B^N}|\nabla V_Q|^2\, dx\,.
\end{align*}
The penultimate term can be rewritten as
\begin{align*}
\fint_{\B^{N}}\langle Q,\nabla V_Q\rangle\, dx 
&
=\fint_{\B^N}\dv (Q^T V_Q)\, dx 
=N\fint_{\S^{N-1}} v_Q (x) \cdot Qx\, d\mathcal H^{N-1}(x)\,.
\end{align*}
Note that for $x\in\S^{N-1}$ we have
\begin{align*}
v_Q(x)\cdot Qx =u(x)\cdot Qx - 1 =-\frac 12 |u(x)-Qx|^2=-\frac 12 |v_Q(x)|^2\,,
\end{align*} 
so the above inequality becomes
\begin{align*}
&
\delta(U)
-c\fint_{\B^N}|\nabla V_Q|^N\, dx
\geq  \frac{1-\kappa}{2}\fint_{\B^N}|\nabla V_Q|^2\, dx 
-\frac N2   \fint_{\S^{N-1}}|v_Q|^2\,d\mathcal H^{N-1}\,.
\end{align*}
Moreover, applying the trace inequality \eqref{eq:improved_trace} to $V_Q$ 
we find
\begin{align*}
\fint_{\B^N}|\nabla V_Q|^2\, dx
&
\geq 2N \fint_{\S^{N-1}}|v_Q|^2\, d\mathcal H^{N-1} 
- N\fint_{\S^{N-1}}|L_{v_Q}|^2\,d\mathcal H^{N-1}
\\
&
= 2N \fint_{\S^{N-1}}|v_Q|^2\, d\mathcal H^{N-1} 
- N\fint_{\S^{N-1}}|(A_u-Q)x|^2\,d\mathcal H^{N-1}(x)\,.
\end{align*}
Choosing $\kappa=1/2$, we infer
\begin{align*}
\delta(U)
-c\fint_{\B^N}|\nabla V_Q|^N\, dx
&
\geq   -\frac N4   \fint_{\S^{N-1}}|(A_u-Q)x|^2\,d\mathcal H^{N-1}(x)
\\
&
\geq - \bar{c}|A_u-Q|^2\,,
\end{align*}
for some $\bar{c}>0$ depending only on $N$, which implies \eqref{eq:prelim_est} because $V_Q(x)=U(x)-Qx$ .
\end{proof}

\section{Proof of Proposition~\ref{p:stab_est_O}}
\label{s:proof_stab_est_0}

To conclude the proof of \eqref{eq:stab_est_O} from Lemma~\ref{l:prelim_est},
we need to control the last term in
the preliminary estimate \eqref{eq:prelim_est}.
We do this in two steps: 
in Lemma~\ref{l:quad_stab_lin} we use again the improved trace inequality \eqref{eq:improved_trace} to control $u-A_u$ in terms of the deficit $\delta(U)$,
and in Lemma~\ref{l:distO} 
we control the distance of $A_u$ to isometries.
This last step is the one that departs the most from the strategy in \cite{HirschZemas2022,GuerraLamyZemas2025}
which does not seem easily applicable here.

%

\begin{lem}\label{l:quad_stab_lin}
For any $U\in W^{1,N}(\B^N;\R^N)$ such that $u=\tr U$ is $\S^{N-1}$-valued and has zero average, we have
\begin{align*}
\delta(U)= \fint_{\B^N}\left(\frac{|\nabla U|^2}N \right)^{N/2}\, dx -1
\geq 
 \frac{N}{2}
\fint_{\S^{N-1}}|u(x)-A_ux|^2\, d\mathcal H^{N-1}(x)
\,,
\end{align*}
where $A_u\in\R^{N\times N}$ is as in Lemma~\ref{l:trace}.
\end{lem}
\begin{proof}
Since $u$ has zero average and a.e. unit length, then \eqref{eq:improved_trace} turns into
\begin{align*}
\frac 1N \fint_{\B^N}|\nabla U|^2\, dx  &
\geq  1 + \fint_{\S^{N-1}}|u-L_u|^2\, d\mathcal H^{N-1} \,,
\end{align*}
where $L_u\colon x\mapsto A_ux$. 
Combining the last bound with the convexity inequality 
\begin{align*}
(1+t)^{\frac N2} \geq 1 +\frac N2 t\quad\forall t\geq 0\,,
\end{align*}
for $t= \fint_{\S^{N-1}}|u-L_u|^2\, d\mathcal H^{N-1} $ and taking into account Jensen's inequality 
\begin{align*}
\fint_{\B^N}\left(\frac{|\nabla U|^2}N \right)^{N/2}\, dx
&
\geq 
\bigg(\frac 1N \fint_{\B^N}|\nabla U|^2\, dx\bigg)^{\frac N2}\,,
\end{align*}
the claimed estimate follows.
\end{proof}

\begin{lem}\label{l:distO}
There exists $C=C(N)$ such that
\begin{align*}
\dist^2(A,O(N))
\leq C\int_{\S^{N-1}}|1-|Ax|^2|^2\, d\mathcal H^{N-1}(x)\,,
\end{align*}
for all $A\in\R^{N\times N}$.
\end{lem}
\begin{proof}
Let $\lambda_1,\ldots,\lambda_N\geq 0$ denote the eigenvalues of the symmetric matrix $A^T A$, so that $|Ax|^2=\sum \lambda_j x_j^2$ for any $x=(x_1, \ldots, x_N) \in \S^{N-1}$, and
\begin{align*}
\int_{\S^{N-1}}|1-|Ax|^2|^2\, d\mathcal H^{N-1}(x)
&
=
\int_{\S^{N-1}}\Big|\sum_j (1-\lambda_j) x_j^2\Big|^2\, d\mathcal H^{N-1}(x)\,.
\end{align*}
Consider the nonnegative quadratic form $Q$ on $\R^N$ given by
\begin{align*}
Q(t_1,\ldots,t_N)=
\int_{\S^{N-1}}\Big|\sum_j t_j x_j^2\Big|^2\, d\mathcal H^{N-1}(x)\,.
\end{align*}
If $Q(t)=0$ then $\sum_j t_j x_j^2=0$ for all $x\in\S^{N-1}$, 
in particular for $x=e_j$ for each $j=1, \ldots, N$, hence $t=0$.
So $Q$ is actually positive definite, hence 
\begin{align*}
Q(t)\geq c \sum_j t_j^2\,,
\end{align*}
for some $c=c(N)>0$, and therefore
\begin{align*}
c \sum_j (1-\lambda_j)^2\leq 
\int_{\S^{N-1}}|1-|Ax|^2|^2\, d\mathcal H^{N-1}(x)\,.
\end{align*}
By the polar decomposition, there exist orthogonal matrices $R_1,R_2\in O(N)$ such that
\begin{align*}
A=R_1 D R_2,\quad D=\mathrm{diag}(\sqrt{\lambda_1},\ldots,\sqrt{\lambda_N})\,.
\end{align*}
By the above we can estimate
\begin{align*}
|D-I|^2
&
=\sum_j (1-\sqrt{\lambda_j})^2 =\sum_j \frac{(1-\lambda_j)^2}{(1+\sqrt{\lambda_j})^2}
\leq \sum_j (1-\lambda_j)^2
\\
&
\leq C \int_{\S^{N-1}}|1-|Ax|^2|^2\, d\mathcal H^{N-1}(x)\,,
\end{align*}
and we deduce the desired inequality on $\dist^2(A,O(N))\leq |A-R_1R_2|^2=|D-I|^2$.
\end{proof}

We can now proceed to the proof of the stability estimate \eqref{eq:stab_est_O}.

\begin{proof}[Proof of Proposition~\ref{p:stab_est_O}]
If $\delta(U)\geq 1$, the estimate \eqref{eq:stab_est_O} follows from
\begin{align*}
\fint_{\B^{N}}|\nabla U-I|^N\,dx \leq 
2^NN^{N/2}+2^N\fint_{\B^N}|\nabla U|^N\, dx \leq C+C\delta(U)\leq 2C \delta(U)\,,
\end{align*}
for some $C=C(N)>0$, so we may assume that  $\delta(U)\leq 1$.
%
Using Lemma~\ref{l:quad_stab_lin} and the fact that $|u|=1$ we obtain
\begin{align*}
\fint_{\S^{N-1}}|1-|A_ux||^2\,d\mathcal H^{N-1}
&
=\fint_{\S^{N-1}}||u(x)|-|A_ux||^2\,d\mathcal H^{N-1}
\\
&
\leq 
\fint_{\S^{N-1}}|u(x)-A_ux|^2\,d\mathcal H^{N-1}
\leq C\,\delta (U)\,.
\end{align*}
As $\delta(U)\leq 1$, this implies in particular $|A_u|\leq C$ for some $C=C(N)>0$,
and therefore
\begin{align*}
\fint_{\S^{N-1}}|1-|A_ux|^2|^2\,d\mathcal H^{N-1}
\leq C (1+|A_u|^2)
\fint_{\S^{N-1}}|1-|A_u x||^2\,d\mathcal H^{N-1}
\leq C\,\delta(U)\,.
\end{align*}
Thus Lemma~\ref{l:distO} gives
$\dist^2(A_u,O(N))\leq C\,\delta(U)$,
so we may choose $Q\in O(N)$ such that $|A_u-Q|^2\leq C\delta(U)$, and plugging this into the 
preliminary estimate \eqref{eq:prelim_est} gives the stability estimate \eqref{eq:stab_est_O}.
\end{proof}

\section{Sharpness of the stability estimates}\label{s:sharp}

In this section we prove the claim of Remark~\ref{r:sharp}.
More precisely, we are going to show optimality of \eqref{eq:bd_stab_est} by  constructing a sequence $\{u_k\}\subset W^{1-1/N,N}(\S^{N-1};\S^{N-1})$ with $\deg(u_k)=1$ such that for
 some positive sequence $\varepsilon_k \to 0$ we have 
\begin{equation}
\label{goal:sharp-bound}
 \mathcal E(u_k)- 1 \lesssim \varepsilon_k^N \lesssim \inf_{\phi\in\Mob(\S^{N-1})}|u_k-\phi|^N_{W^{1-1/N,N}}  \,.
 \end{equation} 
The construction is  similar to 
\cite[Appendix~A]{GuerraLamyZemas2025}, itself adapted from \cite{FigalliZhang2022}.
We fix a cut-off function $\zeta\in C_c^\infty(\R^N)$ such that $\mathbf 1_{B_{1/2}}\leq \zeta\leq\mathbf 1_{B_1}$,
let $\zeta_r(x)=\zeta((x-e_N)/r)$ for $r>0$,
and define 
\begin{align*}
V_k =\id + \e_k \zeta_{\e_k^2} e_1 \in C^{\infty}(\overline\B^N;\R^N)\,,
\end{align*}
for some  $\e_k\in (0,1/4)$.
In particular we have $|V_k|\geq \frac 12$ 
in $B_{1/4}(e_N)$ 
and may define
\begin{align*}
U_k=\zeta_{2\e_k^2}\frac{V_k}{|V_k|} +(1-\zeta_{2\e_k^2})\id\in C^\infty(\overline\B^N;\R^N)\,.
\end{align*}
This map satisfies $|U_k|=1$ on $\mathbb S^{N-1}$, and
\begin{align}\label{eq:UkRk}
U_k=\id +\e_k\zeta_{\e_k^2}e_1 +\e_k^2 R_k,\qquad |R_k|+\e_k^2|\nabla R_k|\leq C\mathbf 1_{B_{2\e_k^2}(e_N)}\,.
\end{align}
Note that by Young's inequality we have $|a+b|^N\leq |a|^N+C(|a||b|^{N-1}+|b|^N)$ for any $a,b \geq 0$, whence using again Young's inequality we also get
\begin{align*}
|\nabla U_k|^N \leq & N^{N/2}+C |\nabla \id| |\nabla (\e_k\zeta_{\e_k^2}e_1 +\e_k^2 R_k)| ^{N-1}+C |\nabla (\e_k\zeta_{\e_k^2}e_1 +\e_k^2 R_k)|^N \\
\leq &N^{N/2} (1+\mathbf 1_{B_{2\e_k^2}(e_N)}) +C |\nabla (\e_k\zeta_{\e_k^2}e_1 +\e_k^2 R_k)|^N \, ,
\end{align*}
and in turn, averaging on the unit ball, as $k \to \infty$ we get
\begin{equation}
\label{eq:E(Uk)-1}
E(U_k)-1 \leq  C \int_{\B^N} |\nabla (\e_k\zeta_{\e_k^2}e_1 +\e_k^2 R_k)|^N\, dx+ \mathcal{O}(\e_k^{2N}) \, .
\end{equation}
Letting 
$u_k=\tr U_k\in C^\infty(\S^{N-1};\S^{N-1})$ 
we find that $\deg(u_k)=1$, and 
combining \eqref{eq:E(Uk)-1} with \eqref{eq:UkRk} we deduce
\begin{align*}
0<\mathcal E(u_k)-1
&\leq E(U_k)-1 
\leq C\e_k^N\int_{\B^N}|\nabla \zeta_{\e_k^2}|^N\, dx + \mathcal O(\e_k^{2N})\,.
\label{eq:RHSuk}
\end{align*}
Thus, the first inequality in \eqref{goal:sharp-bound} follows from the last inequality above once we observe that by change of variable $\int_{\B^N}|\nabla \zeta_{\e_k^2}|^N\, dx \to \int_{\{ x_N<0\}} |\nabla \zeta |^N\, dx > 0$ as $k \to \infty$.

Now let $\phi_k\in\Mob(\S^{N-1})$ be such that
\begin{align*}
\inf_{\phi\in\Mob(\S^{N-1})}|u_k-\phi|^N_{W^{1-1/N,N}} =
|u_k-\phi_k|^N_{W^{1-1/N,N}}+\mathcal O(\e_k^{N+1})\,.
\end{align*}
Since $|u_k -\id_{\S^{N-1}}|_{W^{1-1/N,N}}  \to 0$, 
this implies   $\phi_k\to \id$ in $W^{1-1/N,N}$.
As $\Mob(\S^{N-1})$ is a finite-dimensional Lie group we 
infer $\phi_k\to \id$ in $C^1$ and thus $|\nabla\phi_k|\leq C$.
Here and in what follows $C=C(N)>0$ is a generic constant. 
Using also \eqref{eq:UkRk} we deduce
\begin{align*}
&
|u_k-\phi_k|^N_{W^{1-1/N,N}}
\\
&
\geq \int_{\S^{N-1}\cap B_{2\e_k^2}(e_N)}\int_{\S^{N-1}\cap B_{2\e_k^2}(e_N)}
\frac{|(u_k-\phi_k)(x)-(u_k-\phi_k)(y)|^N}{|x-y|^{2N-2}}\,dx dy
\\
&
\geq \frac 12 
\int_{\S^{N-1}\cap B_{2\e_k^2}(e_N)}\int_{\S^{N-1}\cap B_{2\e_k^2}(e_N)}
\frac{|(u_k-\id)(x)-(u_k-\id)(y)|^N}{|x-y|^{2N-2}}\,dx dy
\\
&
\quad 
-C\int_{\S^{N-1}\cap B_{2\e_k^2}(e_N)}\int_{\S^{N-1}\cap B_{2\e_k^2}(e_N)}
\frac{dxdy}{|x-y|^{N-2}}
\\
&
= \frac {\e_k^N}{2} 
\int_{\S^{N-1}\cap B_{2\e_k^2}(e_N)}\int_{\S^{N-1}\cap B_{2\e_k^2}(e_N)}
\frac{|\zeta_{2\e_k^2}(x)-\zeta_{2\e_k^2}(y)|^N}{|x-y|^{2N-2}}\,dx dy
 +\mathcal O(\e_k^{2N}) \, ,
\end{align*}
where we used $|X+Y|^N\geq \frac 12 |X|^N-C |Y|^N$ 
 with $X=u_k-\id$ and $Y=\id-\phi_k$ and the fact that $\{ \id- \phi_k\}$ are equiLipschitz  
for the second inequality.
Thus, the second inequality in \eqref{goal:sharp-bound} follows from the last inequality above once we observe that by change of variable 
\begin{align*}
 \lim_{k \to \infty}&\int_{\S^{N-1}\cap B_{2\e_k^2}(e_N)}\int_{\S^{N-1}\cap B_{2\e_k^2}(e_N)}
\frac{|\zeta_{2\e_k^2}(x)-\zeta_{2\e_k^2}(y)|^N}{|x-y|^{2N-2}}\,dx dy \\
=&
\lim_{k \to \infty}\int_{\frac{1}{2\e_k^2}\S^{N-1}(-e_N)\cap B_{1}(0)}\int_{\frac{1}{2\e_k^2} \S^{N-1}(-e_N)\cap B_{1}(0)}
\frac{|\zeta (x)-\zeta (y)|^N}{|x-y|^{2N-2}}\,dx dy \\
=&  \int_{ B_{1}(0) \cap{\{ x_N=0\}}}\int_{ B_{1}(0) \cap{\{ y_N=0\}}}
\frac{|\zeta (x)-\zeta (y)|^N}{|x-y|^{2N-2}}\,dx dy > 0 \, .
\end{align*}

\bibliographystyle{acm}
\bibliography{moebius}

\end{document}